\documentclass[11pt]{amsart}
\IfFileExists{lmodern.sty}{\usepackage[T1]{fontenc}\usepackage{lmodern}}{}
\usepackage{amsmath,amssymb,amsthm}
\usepackage[margin=1in,bottom=0.95in]{geometry}
\usepackage[hidelinks]{hyperref}
\hypersetup{
  pdftitle={On the commutant of a class of Toeplitz operators with biharmonic symbols},
  pdfauthor={Aissa Bouhali, Issam Louhichi, Abdelrahman Yousef},
  pdfsubject={Toeplitz operators on the Bergman space},
  pdfkeywords={Toeplitz operator, biharmonic function, Mellin transform}
}
\allowdisplaybreaks[1]

\newtheorem{theorem}{Theorem}[section]
\newtheorem{lemma}[theorem]{Lemma}
\newtheorem{proposition}[theorem]{Proposition}

\newtheorem{conjecture}[theorem]{Conjecture}
\theoremstyle{definition}
\newtheorem{example}[theorem]{Example}
\theoremstyle{remark}
\newtheorem{remark}[theorem]{Remark}
\numberwithin{equation}{section}
\makeatletter
\@namedef{subjclassname@2020}{%
	\textup{2020} Mathematics Subject Classification}
\makeatother
\newcommand{\D}{\mathbb D}
\newcommand{\C}{\mathbb C}
\newcommand{\wh}{\widehat}
\newcommand{\Crt}{\mathcal C_{\mathrm{rt}}}
\DeclareMathOperator{\spanC}{span_{\mathbb C}}
\title{On the commutant of a class of Toeplitz operators with biharmonic symbols}
\date{}
\author[Bouhali \and Louhichi \and Yousef]{Aissa Bouhali$^{1}$ \and Issam Louhichi$^{*,2}$ \and Abdelrahman Yousef$^{3}$}

\thanks{Corresponding author: Issam Louhichi. Email: \texttt{ilouhichi@aus.edu}}

\address[1]{Department of Mathematics,  Higher Normal School of Laghouat, Laghouat, Algeria.\newline  Applied Sciences and Didactics Laboratory, Higher Normal School of Laghouat, Laghouat, Algeria.}
\email{aissa.bouhali@ens-lagh.dz}

\address[2]{Department of Mathematics \& Statistics, American University of Sharjah,  Sharjah, United Arab Emirates.}
\email{ilouhichi@aus.edu}

\address[3]{Department of Mathematics \& Statistics, American University of Sharjah,  Sharjah, United Arab Emirates.}
\email{afyousef@aus.edu}
\begin{document}

\begin{abstract}
Let $\phi(z)=z^m+|z|^2\overline{g(z)}$, where $m\geq3$ is an
integer, $g$ is bounded and analytic on the unit disk $\mathbb D$,
and $g(0)\ne0$. Let $f$ be a nonconstant bounded right-terminating
symbol, i.e.,
\[
 f(re^{i\theta})=\sum_{n=-\infty}^{N}e^{in\theta}f_n(r),
\]
where $N\in\mathbb Z$, $f_N\not\equiv0$, each $f_n$ is a bounded
radial function, and the series converges in $L^2(\mathbb D)$.
We prove that if the Toeplitz operators $T_f$ and $T_\phi$ associated
with $f$ and $\phi$, respectively, commute
on the Bergman space, then $N\in\{m-1,m,m+1,m+2\}$.
Consequently, the vector space of all bounded right-terminating
symbols whose Toeplitz operators commute with $T_\phi$ has dimension
at most five. Each such symbol is uniquely determined by the coefficients of
$1,z^{m-1},z^m,z^{m+1},z^{m+2}$ in $T_f1$. The proof uses the commutation relation applied to monomials. We conjecture that every such symbol is of the form
$f=\alpha\phi+\beta$, where $\alpha,\beta\in\mathbb C$, and show
that it suffices to rule out the three possible highest degrees $m-1$, $m+1$,
and $m+2$. We give counterexamples showing that the conclusion of
the conjecture does not extend to the cases $m=1,2$ or, even when
$m\geq3$, to arbitrary positive even powers of $|z|$ in place of $|z|^2$.
\end{abstract}

\maketitle

\section{Introduction}

One of the major problems in the theory of Toeplitz operators on the
Bergman space is to describe the set of all Toeplitz operators that
commute with a given Toeplitz operator. Since the classical work of
Brown and Halmos \cite{BH} on the corresponding problem on the Hardy
space, considerable attention has been devoted to this problem on the
Bergman space. Important results have been obtained for analytic and
harmonic symbols \cite{AC, Cuckovic, ACR, LT}, as well as for monomial
and quasihomogeneous symbols \cite{CR, LZ, LR}. The problem remains
open for more general classes of symbols.

In particular, Axler, \v{C}u\v{c}kovi\'c, and Rao \cite{ACR} showed
that if a Toeplitz operator with bounded symbol commutes with a
Toeplitz operator whose symbol is bounded, analytic, and nonconstant,
then its symbol is analytic. For harmonic symbols, Le and Tikaradze \cite{LT} obtained
further results under a restriction on the Fourier expansion of the
commuting symbol. Related questions for biharmonic symbols have been
studied in \cite{YA, BLY}. More recently, Al-Naimi and Odetallah
\cite{AO} considered symbols of the form $z^m+|z|^{2\alpha}g(z)$ and,
more generally, $|z|^{2n}g(z)+h(z)$, where $g$ is bounded analytic and
$h$ is bounded harmonic with a finite Fourier expansion.
The examples in Section~\ref{sec:counterexamples} show that the
conclusions of Theorems~1--3 of \cite{AO} do not hold as stated.

In this paper, we consider the bounded biharmonic symbol
\[
 \phi(z)=z^m+|z|^2\overline{g(z)},
\]
where $m\geq3$ is an integer and $g$ is bounded and analytic on the
unit disk, with $g(0)\ne0$. We study bounded symbols $f$ whose Fourier coefficients vanish for all sufficiently large positive indices and for which $T_fT_\phi=T_\phi T_f$,
where $T_f$ denotes the Toeplitz operator with symbol $f$.

In \cite{BLY}, we studied the commutation of two Toeplitz operators
with biharmonic symbols whose components in the Almansi representations
are polynomials. In the present paper, the analytic function $g$ need
not be a polynomial, and the commuting symbol $f$ is not assumed to
be biharmonic.

We prove that the highest Fourier degree of any nonconstant such
symbol belongs to $\{m-1,m,m+1,m+2\}$. As a consequence, the space of
these commuting symbols, including the constants, has dimension at
most five. We conjecture that every such symbol is of the form
$f=\alpha\phi+\beta$, with $\alpha,\beta\in\mathbb C$, and reduce
this question to excluding three possible highest Fourier degrees.
The restrictions on $m$ and the power of $|z|$ are important.
In Section~\ref{sec:counterexamples}, we construct bounded symbols
whose Toeplitz operators are squares of the Toeplitz operators under
consideration. These examples show that the conclusion of the conjecture
does not extend to the cases $m=1$ and $m=2$, even when $g=1$.
The case $m=1$ also shows that
Proposition~3.1 and Theorem~3.3 of \cite{YA} do not hold as stated.
A further family of examples shows that replacing $|z|^2$ by
$|z|^{2\alpha}$ for arbitrary positive integers $\alpha$ does not
lead to the conjectured conclusion, even for $m\geq3$.

\section{Preliminaries}

Let $\D=\{z\in\C:|z|<1\}$, equipped with normalized area measure
$dA=r\,dr\,d\theta/\pi$. The unweighted Bergman space $A^2(\D)$ is
the closed subspace of $L^2(\D,dA)$ consisting of analytic functions.
Let $P:L^2(\D,dA)\to A^2(\D)$ be the orthogonal projection.
For $f\in L^\infty(\D)$, define
\[
 T_fh=P(fh),\qquad h\in A^2(\D).
\]
Then $T_f$ is bounded and $\|T_f\|\leq\|f\|_\infty$.
We use the convention $[A,B]=AB-BA$.

For a radial function $u\in L^\infty(0,1)$, its Mellin transform is
\[
 \wh u(w)=\int_0^1u(r)r^{w-1}\,dr,\qquad \Re w>0.
\]
It is holomorphic in that half-plane and satisfies
\begin{equation}\label{eq:mellin-bound}
 |\wh u(w)|\leq\frac{\|u\|_\infty}{\Re w}.
\end{equation}
We shall also use the following form of the injectivity of the
Mellin transform. Let $u$ and $v$ be radial functions such that
\[
 \int_0^1 (|u(r)|+|v(r)|)r^{b-1}\,dr<\infty
\]
for some $b>0$. Their Mellin transforms are defined for $\Re w\geq b$.
If
\[
 \wh u(a+kp)=\wh v(a+kp)
\]
for all sufficiently large integers $k$, where $a\in\mathbb Z$
and $p$ is a positive integer, then $u=v$ almost everywhere.
Indeed, by replacing $a$ by a sufficiently large term of the
arithmetic progression, we may assume that $a\geq b$ and that the
equality holds for all $k\geq0$. Thus for every polynomial $Q$,
\[
 \int_0^1 (u(r)-v(r))r^{a-1}Q(r^p)\,dr=0.
\]
Since $r\mapsto r^p$ maps $[0,1]$ continuously and bijectively onto
itself, polynomials in $r^p$ are dense in $C[0,1]$. It follows that
$(u-v)r^{a-1}=0$ almost everywhere, and hence $u=v$ almost everywhere.

The angular Fourier coefficients of $f\in L^\infty(\D)$ are
\[
 f_n(r)=\frac1{2\pi}\int_0^{2\pi}
              f(re^{i\theta})e^{-in\theta}\,d\theta.
\]
Each $f_n$ is a bounded radial function. We call $f$ right-terminating
if $f_n=0$ almost everywhere for all sufficiently large integers $n$.
Its Fourier expansion
\[
 f(re^{i\theta})=\sum_{n=-\infty}^{N}e^{in\theta}f_n(r)
\]
is understood in $L^2(\D,dA)$. Whenever a highest degree $N$ is specified,
we require $f_N\not\equiv0$ and $f_n=0$ for all $n>N$.
All equalities between symbols below are understood almost everywhere.

\begin{lemma}[Half-plane uniqueness]\label{lem:uniqueness}
Let $F$ be holomorphic on a right half-plane $\Re z>a$, and suppose
\[
 |F(z)|\leq C(1+|z|)^q
\]
there for some nonnegative integer $q$. If $F(k)=0$ at every sufficiently
large positive integer $k$, then $F$ is identically zero.
\end{lemma}

\begin{proof}
After translating the half-plane, divide $F$ by a sufficiently large
power of a linear factor whose zero lies outside the half-plane.
The quotient is bounded and holomorphic. The classical zero-set
uniqueness theorem on a half-plane applies because the translated
positive integers have a divergent sum of reciprocals.
For the bounded version see \cite[p.~102]{Rem}; the same polynomial
growth reduction is recorded in \cite[Lemma~5]{LT}.
\end{proof}

\begin{lemma}[Periodic functions of polynomial growth]\label{lem:periodic}
Suppose $F$ is holomorphic on $\Re z>a$, has at most polynomial growth
there, and satisfies $F(z+\tau)=F(z)$ for a fixed real $\tau>0$.
Then $F$ is constant.
\end{lemma}

\begin{proof}
Translate arguments to the right by integer multiples of $\tau$ to
extend $F$ to an entire periodic function. On a fixed vertical strip
strictly inside the original half-plane, $F$ is bounded by a polynomial
in $1+|\Im z|$. Periodicity gives the same type of bound on the whole
plane. Cauchy estimates imply that the extension is a polynomial.
A polynomial with a nonzero period is constant.
\end{proof}

\begin{lemma}[Action of a quasihomogeneous symbol]\label{lem:action}
Let $u\in L^\infty(0,1)$ be radial, $s\in\mathbb Z$, and $k\geq0$.
Then
\begin{equation}\label{eq:action}
 T_{e^{is\theta}u}(z^k)=
 \begin{cases}
  2(k+s+1)\wh u(2k+s+2)z^{k+s},& k+s\geq0,\\
  0,& k+s<0.
 \end{cases}
\end{equation}
In particular, whenever $\gamma>-2$ and the action is interpreted
by its absolutely convergent projection coefficients,
\begin{equation}\label{eq:power-action}
 T_{e^{is\theta}r^\gamma}(z^k)=
 \begin{cases}
 \displaystyle\frac{2k+2s+2}{2k+\gamma+s+2}z^{k+s},&k+s\geq0,\\[6pt]
 0,&k+s<0.
 \end{cases}
\end{equation}
For $\gamma<0$, this coefficient formula does not assert boundedness
of the corresponding Toeplitz operator.
\end{lemma}

\begin{proof}
Angular orthogonality leaves only the output monomial $z^{k+s}$.
Its squared norm is $(k+s+1)^{-1}$, and its projection coefficient
is therefore
\[
 2(k+s+1)\int_0^1u(r)r^{2k+s+1}\,dr
\]
when $k+s\geq0$. If $k+s<0$, every projection coefficient vanishes.
For $u(r)=r^\gamma$ the radial integral gives
\eqref{eq:power-action}.
\end{proof}

For later use, we also record the formula
\begin{equation}\label{eq:negative-action}
 T_{r^2\overline z^{\,l}}(z^k)=
 \begin{cases}
 \displaystyle\frac{k-l+1}{k+2}z^{k-l},&k\geq l,\\[5pt]
 0,&k<l.
 \end{cases}
\end{equation}
Formula~\eqref{eq:action} also shows that, for a right-terminating
symbol with highest degree $N$, $T_fz^k$ is a polynomial of degree
at most $k+N$ if $k+N\geq0$, and is zero otherwise. Thus the Fourier comparisons used below can be justified
by comparing individual polynomial coefficients. In a composition,
the truncation threshold is determined by the degree of the monomial
on which each factor actually acts.

\begin{lemma}[Commutation with $T_{z^m}$]\label{lem:homogeneous}
Let $m\geq1$, $s\in\mathbb Z$, and $u\in L^\infty(0,1)$ be radial.
If
\[
 [T_{z^m},T_{e^{is\theta}u}]=0,
\]
then $u(r)=c r^s$ for some $c\in\C$ when $s\geq0$, and $u=0$
when $s<0$.
\end{lemma}

\begin{proof}
For all sufficiently large integers $k$, \eqref{eq:action} gives
$A(k)=A(k+m)$, where
\[
 A(z)=2(z+s+1)\wh u(2z+s+2).
\]
On a sufficiently far right half-plane, $A$ is holomorphic and has
at most linear growth by \eqref{eq:mellin-bound}.
By Lemma~\ref{lem:uniqueness}, the difference equation holds throughout
that half-plane, and Lemma~\ref{lem:periodic} gives $A(z)=c$.
Consequently,
\[
 \wh u(w)=\frac{c}{w+s}
\]
for all sufficiently large $\Re w$. Uniqueness of the Mellin transform gives
$u(r)=c r^s$ almost everywhere. If $s<0$, boundedness forces $c=0$.
\end{proof}

\section{Main results}

Fix an integer $m\geq3$ and $g\in H^\infty(\D)$ with
\[
 g(z)=\sum_{j=0}^\infty a_jz^j,\qquad a_0\ne0,
 \qquad
 \phi(z)=z^m+|z|^2\overline{g(z)}.
\]
Let $\Crt(\phi)$ denote the vector space of bounded
right-terminating symbols $f$ for which $[T_f,T_\phi]=0$.
For a polynomial $Q$, let $[z^j]Q$ denote its coefficient at $z^j$.

\begin{theorem}[Highest Fourier degree and dimension]
\label{thm:main}
Under the preceding assumptions, we have the following.
\begin{enumerate}
\item If $f\in\Crt(\phi)$ is nonconstant and has highest Fourier degree
$N$, then
\begin{equation}\label{eq:four-degrees}
 N\in\{m-1,m,m+1,m+2\},
 \qquad f_N(r)=c_Nr^N
 \quad\text{for some }c_N\ne0.
\end{equation}
\item The linear map
\begin{equation}\label{eq:five-coordinates}
 \Lambda(f)=
 \bigl([z^0]T_f1,\,[z^{m-1}]T_f1,\,[z^m]T_f1,\,
       [z^{m+1}]T_f1,\,[z^{m+2}]T_f1\bigr)
\end{equation}
from $\Crt(\phi)$ to $\C^5$ is injective. In particular,
\begin{equation}\label{eq:dimension}
 2\leq\dim\Crt(\phi)\leq5.
\end{equation}
\end{enumerate}
\end{theorem}

To prove the theorem, we first solve the following commutation equation for a radial function $u$.

\begin{lemma}[A commutation equation for a radial function]\label{lem:single-radial-forcing}
Let $m\geq3$ and $N\geq1$ be integers, put $s=N-m$, and let
$d\in\mathbb C\setminus\{0\}$. On the unweighted Bergman space
$A^2(\D)$, set $S_j=T_{z^j}$ and $D=T_{|z|^2}$.
There is a bounded radial function $u$ satisfying
\begin{equation}\label{eq:single-forcing}
 [S_m,T_{e^{is\theta}u}]=d[S_N,D]
\end{equation}
if and only if
\[
 s\in\{-1,0,1,2\}.
\]
For $s=-1$ the bounded solution is unique and is given by
\begin{equation}\label{eq:solution-minus-one}
 u(r)=2d\,r^{-1}\int_0^r
       \frac{t^3-t^{2m+1}}{1-t^{2m}}\,dt.
\end{equation}
For $s=0,1,2$, all bounded solutions are
\begin{equation}\label{eq:solution-nonnegative}
 u(r)=C r^s+2d\,r^s\int_r^1
       \frac{t^{2m+1}-t^{1-2s}}{1-t^{2m}}\,dt,
 \qquad C\in\mathbb C.
\end{equation}
In particular, for $s=0$ this is the family $u(r)=d r^2+\beta$,
$\beta\in\mathbb C$.
All equalities involving radial symbols hold almost everywhere.
\end{lemma}

\begin{proof}
By \eqref{eq:action}, $Dz^k=(k+1)(k+2)^{-1}z^k$.
For sufficiently large integers $k$, equation \eqref{eq:single-forcing}
therefore implies
\begin{equation}\label{eq:scalar-difference}
 A(k)-A(k+m)
 =d\left(\frac1{k+N+2}-\frac1{k+2}\right),
 \qquad
 A(z)=2(z+s+1)\wh u(2z+s+2).
\end{equation}

Choose $R>0$ sufficiently large that $2R+s+2>0$. By
\eqref{eq:mellin-bound}, $A$ is holomorphic and has at most linear
growth on $\Re z>R$. Lemma~\ref{lem:uniqueness}, applied to the
difference of the two sides of \eqref{eq:scalar-difference}, shows
that the equation holds for all $\Re z>R$.

Define
\begin{equation}\label{eq:H-definition}
 H(z)=d\sum_{j=0}^\infty
 \left(\frac1{z+N+2+mj}-\frac1{z+2+mj}\right).
\end{equation}
The series converges locally uniformly on $\Re z>-2$;
on every half-plane $\Re z\geq R>-2$ it is uniformly bounded.
It satisfies
\[
 H(z)-H(z+m)
 =d\left(\frac1{z+N+2}-\frac1{z+2}\right).
\]
Thus $A-H$ is $m$-periodic and has at most linear growth on
$\Re z>R$. By Lemma~\ref{lem:periodic}, it is constant. Hence,
for some $C\in\mathbb C$,
\begin{equation}\label{eq:A-constant-H}
 A(z)=C+H(z),\qquad \Re z>R.
\end{equation}

For large $\Re z$, summing the geometric series under the integral
in \eqref{eq:H-definition} gives
\[
 H(z)=2d\int_0^1
 \frac{t^{2N+3}-t^3}{1-t^{2m}}t^{2z}\,dt.
\]
Using $N=m+s$, define the function
\begin{equation}\label{eq:general-integral}
 v_C(r)=C r^s+2d\,r^s\int_r^1
       \frac{t^{2m+1}-t^{1-2s}}{1-t^{2m}}\,dt.
\end{equation}
Fubini's theorem gives
\begin{align*}
 \wh v_C(2z+s+2)
 &=\frac{C}{2(z+s+1)}\\
 &\quad+2d\int_0^1\frac{t^{2m+1}-t^{1-2s}}{1-t^{2m}}
       \left(\int_0^t r^{2z+2s+1}\,dr\right)dt\\
 &=\frac{C+H(z)}{2(z+s+1)}.
\end{align*}
Here $\Re z$ is sufficiently large. The quotient in \eqref{eq:general-integral} has a finite limit at $t=1$. At zero, $v_C$ has at most
power and logarithmic growth, so the displayed integrals are
absolutely convergent for large $\Re z$.
It follows from uniqueness of the Mellin transform that $u=v_C$ almost
everywhere.

Suppose first that $s>1$. Formula \eqref{eq:general-integral} gives
\begin{equation}\label{eq:positive-asymptotic}
 \lim_{r\downarrow0}\frac{v_C(r)}{r^{2-s}}
 =-\frac{d}{s-1}.
\end{equation}
Indeed, the integrand is asymptotic to $-t^{1-2s}$ at zero;
the term $C r^s$ is of smaller order.
Since $d\ne0$, boundedness is impossible for $s\geq3$.
For $s=2$ the function has a finite limit $-d$ at zero.
For $s=1$ its possible logarithmic term is
$-2d\,r\log(1/r)$, which is bounded. For $s=0$, the integral term, including the factor $2d$,
is $-d(1-r^2)$.
Thus \eqref{eq:solution-nonnegative} is bounded for $s=0,1,2$.
Since $s\geq0$, both terms on the left of \eqref{eq:single-forcing}
are given by the first case of \eqref{eq:action} for every $k\geq0$.
The Mellin identity \eqref{eq:A-constant-H} and the difference
identity for $H$, which extend by analytic continuation to every integer $k\geq0$, verify
\eqref{eq:single-forcing} on every monomial. Boundedness of the
operators and density of polynomials then verify it on $A^2(\D)$.

It remains to examine $s<0$. Since $N=m+s\geq1$, we have
$-m<s<0$. The integral in \eqref{eq:general-integral} converges
at zero. Boundedness forces cancellation of its coefficient of
$r^s$, giving the only possible bounded solution
\begin{equation}\label{eq:negative-candidate}
 u(r)=2d\,r^s\int_0^r
       \frac{t^{1-2s}-t^{2m+1}}{1-t^{2m}}\,dt.
\end{equation}
This function is $O(r^{2-s})$ at zero. Since $-s<m$, its
quotient by $d$ is strictly positive on $(0,1)$.
This estimate shows that
$A(z)=2(z+s+1)\wh u(2z+s+2)$ is holomorphic on $\Re z>-2$.
Thus \eqref{eq:A-constant-H} and
\eqref{eq:scalar-difference} extend to that half-plane.

If $s\leq-2$, put $k_0=-s-2\geq0$.
Then $k_0+s=-2$, so the first term
$S_mT_{e^{is\theta}u}(z^{k_0})$ is zero by
\eqref{eq:action}, whereas $k_0+N=m-2\geq1$.
Equation~\eqref{eq:single-forcing} therefore requires
\[
 -A(k_0+m)
 =d\left(\frac1{k_0+N+2}-\frac1{k_0+2}\right).
\]
Comparison with the extended
\eqref{eq:scalar-difference} forces $A(k_0)=0$.
But
\[
 A(k_0)=-2\wh u(-s-2)\ne0,
\]
because the integral converges and $u(r)/d>0$ on $(0,1)$.
This contradiction excludes every $s\leq-2$.

For $s=-1$, formula \eqref{eq:negative-candidate} becomes
\eqref{eq:solution-minus-one}, which is bounded. For $k\geq1$,
both terms in the commutator are given by the first case of \eqref{eq:action} and the
difference identity verifies the equation. For $k=0$,
$A(0)=2(0)\wh u(1)=0$, so that same difference identity is
the required equation at $k=0$. This proves existence for $s=-1$.
\end{proof}

\begin{proof}[Proof of Theorem~\ref{thm:main}]
Let $f\in\Crt(\phi)$ be nonconstant and let $N$ be its highest
nonzero Fourier degree. The largest Fourier shift in the commutator
with $T_{z^m}$ is $N+m$. Every Fourier shift in the commutator with
$T_{|z|^2\overline g}$ is at most $N$. Comparing the shift $N+m$
therefore gives
\[
 [T_{z^m},T_{e^{iN\theta}f_N}]=0.
\]
Lemma~\ref{lem:homogeneous} rules out $N<0$, and for $N\geq0$ gives
$f_N(r)=c_Nr^N$ with $c_N\ne0$.

If $N=0$, then $f_0$ is constant. Subtracting that constant leaves
a nonzero right-terminating symbol with only negative Fourier
degrees, still commuting with $T_\phi$. The preceding argument
rules out such a symbol. Hence $N\geq1$.

Next compare the Fourier shift $N$ in the identity
$[T_f,T_{z^m}+T_{|z|^2\overline g}]=0$.
In the commutator with $T_{z^m}$, this shift comes from the
coefficient of degree $N-m$. In the commutator with
$T_{|z|^2\overline g}$, an index pair must satisfy $n-l=N$,
with $n\leq N$ and $l\geq0$. Thus only $n=N,l=0$ contributes.
It follows that
\begin{equation}\label{eq:highest-forcing}
 [T_{z^m},T_{e^{i(N-m)\theta}f_{N-m}}]
 =c_N\overline{a_0}[T_{z^N},T_{r^2}].
\end{equation}
This is where the assumption $g(0)\ne0$ is used: since
$a_0=g(0)$ and $c_N\ne0$, we have $c_N\overline{a_0}\ne0$. Applying
Lemma~\ref{lem:single-radial-forcing} with $s=N-m$ proves
\eqref{eq:four-degrees}.

To prove injectivity of $\Lambda$, suppose $\Lambda(f)=0$.
If $f$ were nonconstant, its highest degree $N$ would belong
to the four-element set in \eqref{eq:four-degrees}, with
$f_N(r)=c_Nr^N$. Formula~\eqref{eq:action} at $k=0$ then gives
\[
 [z^N]T_f1
 =2(N+1)\int_0^1c_Nr^N r^{N+1}\,dr
 =c_N\ne0,
\]
contradicting $\Lambda(f)=0$. Hence $f$ is constant, and
the constant coefficient of $T_f1$ is zero, so $f=0$.
This proves injectivity and the upper bound in \eqref{eq:dimension}.
Finally, $1$ and $\phi$ are linearly independent elements of
$\Crt(\phi)$, since $\phi$ has nonzero Fourier coefficient at
degree $m$. This proves the lower bound.
\end{proof}

\begin{remark}[The five coefficients]\label{rem:coordinates}
In terms of the Mellin transforms of the radial coefficients,
the coordinates of $\Lambda(f)$ are given by
\[
 \Lambda(f)=\bigl(
 2\wh f_0(2),\
 2m\wh f_{m-1}(m+1),\
 2(m+1)\wh f_m(m+2),\
\]
\[
 \hspace{35mm}
 2(m+2)\wh f_{m+1}(m+3),\
 2(m+3)\wh f_{m+2}(m+4)
 \bigr).
\]

\end{remark}

\subsection{The conjecture}

Theorem~\ref{thm:main} leaves three possible highest degrees in
addition to $m$. The following proposition gives equivalent forms of the conjecture.

\begin{proposition}[Equivalent forms of the conjecture]
\label{prop:affine-reduction}
Under the assumptions of Theorem~\ref{thm:main}, the following
statements are equivalent:
\begin{enumerate}
\item $\Crt(\phi)=\spanC\{1,\phi\}$.
\item Every nonconstant member of $\Crt(\phi)$ has highest
Fourier degree $m$.
\item No member of $\Crt(\phi)$ has highest Fourier degree
$m-1$, $m+1$, or $m+2$.
\end{enumerate}
\end{proposition}

\begin{proof}
The implication (1)$\Rightarrow$(2) follows because $\phi$ has
highest Fourier degree $m$. The equivalence of (2) and (3) follows
from Theorem~\ref{thm:main}.

Assume (2), and let $f\in\Crt(\phi)$ be nonconstant. Its highest Fourier term is $c_mz^m$ with $c_m\ne0$. Set
\[
 h=f-c_m\phi.
\]
Then $h\in\Crt(\phi)$, and its coefficient at degree $m$ is zero.
It has no nonzero Fourier coefficient above $m$.
If $h$ were nonconstant, (2) would give highest degree $m$,
a contradiction. Thus $h=\beta$, which yields
$f=c_m\phi+\beta$. Conversely, every such symbol commutes
with $T_\phi$ by linearity. This proves (1).
\end{proof}

\begin{conjecture}\label{conj:affine}
For every integer $m\geq3$ and every $g\in H^\infty(\D)$ with
$g(0)\ne0$,
\[
 \Crt\bigl(z^m+|z|^2\overline{g(z)}\bigr)
 =
 \spanC\bigl\{1,z^m+|z|^2\overline{g(z)}\bigr\}.
\]
\end{conjecture}

By Proposition~\ref{prop:affine-reduction}, establishing
it requires exclusion of the three degrees
$m-1$, $m+1$, and $m+2$.
Lemma~\ref{lem:single-radial-forcing} alone cannot rule them out,
since the equation in that lemma has a bounded solution in each case.
One must therefore use further conditions from the commutation relation.

\section{Counterexamples}\label{sec:counterexamples}

In this section, we show why the assumptions in
Conjecture~\ref{conj:affine} are important. The idea is to find symbols
$\phi$ for which $(T_\phi)^2$ is itself a Toeplitz operator with a
bounded right-terminating symbol. Such an operator necessarily
commutes with $T_\phi$, but need not be a linear combination of
$T_\phi$ and the identity.

\subsection{The cases \texorpdfstring{$m=1$ and $m=2$}{m=1 and m=2}}

The conclusion of Conjecture~\ref{conj:affine} does not extend to the
cases $m=1$ and $m=2$, even when $g$ is the constant function $1$.

\begin{example}\label{ex:small-m}
For $m=1,2$, let $\phi_m(z)=z^m+|z|^2$. For $z=re^{i\theta}$ with
$r>0$, define
\begin{align}
 F_1(re^{i\theta})&=
 z^2+e^{i\theta}(r+r^3+2r\log r)
 +r^2+2r^2\log r,\label{eq:m1-example}\\
 F_2(re^{i\theta})&=
 z^4+e^{2i\theta}(-1+2r^2+r^4)
 +r^2+2r^2\log r.\label{eq:m2-example}
\end{align}
Set $F_1(0)=F_2(0)=0$. Both symbols are bounded and right-terminating.
Although $F_2$ is not continuous at the origin, this does not affect
the example, since changing the value of a symbol at a single point
does not change its Toeplitz operator. Moreover,
\[
 T_{F_m}=(T_{\phi_m})^2,\qquad m=1,2.
\]
Thus $[T_{F_m},T_{\phi_m}]=0$, and, since $F_m$ has highest Fourier
degree $2m$, it is not of the form $\alpha\phi_m+\beta$ for
$\alpha,\beta\in\C$.
\end{example}

\begin{proof}
Write $S=T_z$, $D=T_{r^2}$ and $\lambda_k=(k+1)/(k+2)$. For
$m=1,2$, we have $T_{\phi_m}=S^m+D$, and hence
\begin{equation}\label{eq:small-m-square}
 (T_{\phi_m})^2(z^k)
 =z^{k+2m}+(\lambda_k+\lambda_{k+m})z^{k+m}+\lambda_k^2z^k.
\end{equation}
Using the identity
\[
 \int_0^1r^{a-1}\log r\,dr=-\frac1{a^2},\qquad a>0,
\]
and~\eqref{eq:action}, we obtain
\begin{align*}
 T_{e^{i\theta}(r+r^3+2r\log r)}(z^k)
 &=\left(1+\frac{k+2}{k+3}-\frac1{k+2}\right)z^{k+1}\\
 &=(\lambda_k+\lambda_{k+1})z^{k+1}.
\end{align*}
Similarly, by \eqref{eq:power-action},
\begin{align*}
 T_{e^{2i\theta}(-1+2r^2+r^4)}(z^k)
 &=(k+3)\left(-\frac1{k+2}+\frac2{k+3}
             +\frac1{k+4}\right)z^{k+2}\\
 &=\left(2-\frac1{k+2}-\frac1{k+4}\right)z^{k+2}\\
 &=(\lambda_k+\lambda_{k+2})z^{k+2}.
\end{align*}
The radial term, which is the same in both symbols, satisfies
\[
 T_{r^2+2r^2\log r}(z^k)
 =\left(\frac{k+1}{k+2}-\frac{k+1}{(k+2)^2}\right)z^k
 =\lambda_k^2z^k.
\]
Together with the analytic terms, these calculations give
$T_{F_m}(z^k)=(T_{\phi_m})^2(z^k)$ by \eqref{eq:small-m-square}
for every $k\geq0$. The functions $r\log r$ and $r^2\log r$ tend to
zero as $r\downarrow0$, so both $F_1$ and $F_2$ are bounded.
The result follows from the density of polynomials in $A^2(\D)$.
\end{proof}

We note that the symbol $F_1$ in \eqref{eq:m1-example} is a
counterexample to Proposition~3.1 (p.~1651) and Theorem~3.3
(p.~1656) of \cite{YA}. For completeness, we indicate the error
in the exclusion of $N=2$ in the proof of Proposition~3.1.
With the notation of \cite{YA}, put $d=c_2\overline{a_0}$.
Equation~(3.1) of that paper, for $N=2$, reads
\[
 2(k+3)\wh f_1(2k+5)-2(k+2)\wh f_1(2k+3)
 =d\left(\frac1{k+2}-\frac1{k+4}\right).
\]
The bounded radial solutions are
\[
 f_1(r)=C r+d r^3+2d r\log r,\qquad C\in\C.
\]
Indeed, the action formula gives
\[
 2(k+2)\wh f_1(2k+3)
 =C+d-\frac{d}{k+2}-\frac{d}{k+3},
\]
and subtracting this equality from the one with $k+1$ in place of
$k$ verifies the difference equation. If $u$ is the difference of two bounded radial solutions, then
$[T_z,T_{e^{i\theta}u}]=0$. Lemma~\ref{lem:homogeneous} therefore
gives $u(r)=cr$ for some constant $c$.
Thus the coefficient of $r\log r$ in equation~(3.5) on p.~1653
of \cite{YA} should be $2d$ rather than $-d/2$, and the corresponding
term in the Mellin transform in equation~(3.6) is $-2d/(w+1)^2$.
With the correct expression, equation~(3.1) at $k=1$ is an identity and does not
imply $c_2=0$. This explains why the case $N=2$ cannot be ruled out
in Proposition~3.1 of \cite{YA}.

\subsection{Higher powers of \texorpdfstring{$|z|$}{the modulus of z}}

One may also ask whether the conclusion of
Conjecture~\ref{conj:affine} remains true if $|z|^2$ is replaced by
$|z|^{2\alpha}$, where $\alpha$ is a positive integer.
The following example shows that this is not the case, even for
$m\geq3$ and $g=1$.

\begin{example}\label{ex:higher-power}
Let $m\geq1$ be an integer and set
\[
 \phi(z)=z^m+|z|^{2m}.
\]
For $z=re^{i\theta}$ with $r>0$, define
\begin{equation}\label{eq:higher-power-example}
 \begin{aligned}
 f(re^{i\theta})={}&z^{2m}
 +e^{im\theta}(r^m+r^{3m}+2mr^m\log r)\\
 &+r^{2m}+2mr^{2m}\log r.
 \end{aligned}
\end{equation}
Set $f(0)=0$. The symbol $f$ is bounded and right-terminating, with
highest Fourier degree $2m$.
Moreover,
\[
 T_f=(T_\phi)^2.
\]
In particular, $T_f$ commutes with $T_\phi$, but $f$ is not of the
form $a\phi+b$ for any $a,b\in\C$.
\end{example}

\begin{proof}
By \eqref{eq:power-action},
\[
 T_\phi(z^k)=z^{k+m}+\frac{k+1}{k+m+1}z^k.
\]
Applying $T_\phi$ once more, we obtain
\begin{equation}\label{eq:higher-power-square}
 \begin{aligned}
 (T_\phi)^2(z^k)
 ={}& z^{k+2m}
 +\left(\frac{k+1}{k+m+1}
       +\frac{k+m+1}{k+2m+1}\right)z^{k+m}\\
 &+\left(\frac{k+1}{k+m+1}\right)^2z^k.
 \end{aligned}
\end{equation}
On the other hand, the radial coefficients of $f$ at degrees $m$
and $0$ have Mellin transforms
\[
 \wh f_m(w)=\frac{1}{w+m}+\frac{1}{w+3m}
                  -\frac{2m}{(w+m)^2},
 \qquad
 \wh f_0(w)=\frac{1}{w+2m}-\frac{2m}{(w+2m)^2}.
\]
Thus
\begin{align*}
 2(k+m+1)\wh f_m(2k+m+2)
 &=1+\frac{k+m+1}{k+2m+1}-\frac{m}{k+m+1}\\
 &=\frac{k+1}{k+m+1}+\frac{k+m+1}{k+2m+1},
\end{align*}
and
\begin{align*}
 2(k+1)\wh f_0(2k+2)
 &=\frac{k+1}{k+m+1}-\frac{m(k+1)}{(k+m+1)^2}\\
 &=\left(\frac{k+1}{k+m+1}\right)^2.
\end{align*}
Since $e^{2im\theta}f_{2m}(r)=z^{2m}$,
\eqref{eq:action} and \eqref{eq:higher-power-square} give
$T_f(z^k)=(T_\phi)^2(z^k)$ for every $k\geq0$.
The functions $r^m\log r$ and $r^{2m}\log r$ tend to zero
as $r\downarrow0$, so $f$ is bounded. By density of polynomials,
$T_f=(T_\phi)^2$. Finally, $f$ has highest Fourier degree $2m$, whereas
$a\phi+b$ has no nonzero Fourier coefficient above degree $m$.
\end{proof}

Example~\ref{ex:higher-power} is a counterexample to all three
theorems in Section~3 of \cite{AO}. Indeed, taking $\alpha=m$ and
$g=1$ in Theorem~1 of \cite{AO} gives $N=2m\ne m$, and the same
example contradicts the conclusion of Theorem~2 that $f$ is of the
form $a\phi+b$. It also contradicts Theorem~3 by taking
$n=m$, $g=1$, and $h(z)=z^m$. In all three cases, $f$ is bounded and
has only three nonzero Fourier coefficients, while $g(0)=1$.

These examples explain why we restrict our attention to the specific
class of biharmonic symbols in Conjecture~\ref{conj:affine}, with
$m\geq3$ and the power of $|z|$ equal to two.

\end{document}